\documentclass[11pt]{article}
\usepackage[a4paper,margin=24mm]{geometry}
\usepackage{amsmath,amssymb,amsthm}
\newcounter{proofstep}
\newcommand{\proofstep}[2]{%
	\par\medskip
	\refstepcounter{proofstep}%
	\label{#2}%
	\noindent\textbf{Step \theproofstep. #1.}\par
}
\usepackage{lmodern}
\usepackage{xcolor}
\usepackage{tikz}
\usepackage{caption}
\usetikzlibrary{arrows}
\usepackage[colorlinks=true,linkcolor=blue!55!black,citecolor=blue!55!black,urlcolor=blue!55!black]{hyperref}
\newtheorem{theorem}{Theorem}[section]
\newtheorem{lemma}[theorem]{Lemma}
\newtheorem{problem}[theorem]{Problem}
\newtheorem{question}[theorem]{Question}
\newtheorem{claim}{Claim}
\newtheorem{conjecture}[theorem]{Conjecture}

\title{Partitions of Digraphs with Prescribed Connectivity}
\author{Yumeng Jian\quad Yunshu Gao\quad Jia Zhou\thanks{Corresponding author. Email: \texttt{jiazhou\_99@163.com}.}\\[0.15em]
	{\small School of Mathematics and Statistics, Ningxia University, Yinchuan, 750021, China}}
\date{}
\hypersetup{pdftitle={Partitions of Digraphs with Prescribed Connectivity}}
\begin{document}
	\maketitle
	
	\begin{abstract}
		We prove that for all integers $t\ge2$ and positive integers $k_1,\ldots,k_t,\ell$, every strongly $100(\ell+\sum_{i=1}^t k_i)$-connected digraph $D$ in which every vertex has at most $\ell-1$ non-neighbours admits a partition $V(D)=V_1\mathbin{\dot\cup}\cdots\mathbin{\dot\cup}V_t$ such that each induced subdigraph $D[V_i]$ is strongly $k_i$-connected and the spanning subdigraph consisting of all arcs between distinct parts is strongly $(\sum_{i=1}^t k_i)$-connected. For $\ell=1$, this resolves Questions~5.1 and~5.3 of Gir\~ao and Letzter [Combinatorica \textbf{45} (2025), 34] for tournaments; for $k_1=\cdots=k_t$, it proves Conjecture~4.1 of Qi, Yan and Zhou [arXiv:2402.16593v1] in a stronger form. The dependence on $\ell+\sum_{i=1}^t k_i$ is optimal up to an absolute constant factor for a bound uniform over $t\ge2$. We also disprove Conjecture~4.2 of Qi, Yan and Zhou as originally stated.
	\end{abstract}
	
	\section{Introduction}\label{sec:introduction}
	Connectivity partition problems ask whether the vertex set of a highly connected graph or digraph can be partitioned into parts whose induced subgraphs or subdigraphs have prescribed connectivities. For a positive integer $k$, a graph (resp., digraph) is $k$-connected (resp., strongly $k$-connected or $k$-strong) if it has at least $k+1$ vertices and remains connected (resp., strongly connected) after deleting fewer than $k$ vertices. We call a digraph strong if every ordered pair of distinct vertices is joined by a directed path. The strong connectivity $\kappa(D)$ of a digraph $D$ is the largest positive integer $k$ for which $D$ is $k$-strong, or zero if no such $k$ exists.
	
	Hajnal~\cite{Hajnal1983} and Thomassen~\cite{Thomassen1983} showed that, for every positive integer $k$, there exists an integer $f(k)$ such that every $f(k)$-connected graph admits a vertex partition into two $k$-connected induced subgraphs. K\"uhn and Osthus~\cite{KuhnOsthus2003} subsequently strengthened this result by requiring every vertex in one part to have many neighbours in the other. More recently, Zhou, Yan and Gao obtained a linear connectivity bound for this problem in their preprint~\cite{our2026}. These results motivate the corresponding questions for digraphs.
	
	Throughout this paper, all digraphs are finite and have no loops or multiple arcs, but opposite arcs are allowed. For a digraph $D$, let $V(D)$ and $A(D)$ denote its vertex set and arc set, respectively, and write $|D|=|V(D)|$. For $X\subseteq V(D)$, let $D[X]$ denote the subdigraph induced by $X$ and write $D-X=D[V(D)\setminus X]$. For a nonnegative integer $m$, write $[m]=\{1,\ldots,m\}$, where $[0]=\varnothing$.
	
	A tournament is a digraph in which there is exactly one arc between every pair of distinct vertices. A tournament is transitive if its vertices can be ordered so that every arc is directed from an earlier vertex to a later vertex. Thomassen posed the following problem (see~\cite{KOT}).
	\begin{problem}\label{prob:thomassen}
		Let $t\ge2$ and let $k_1,\ldots,k_t$ be positive integers. Does there exist a positive integer $K$ such that every $K$-strong tournament $T$ admits a partition $V(T)=V_1\mathbin{\dot\cup}\cdots\mathbin{\dot\cup}V_t$ such that $T[V_i]$ is $k_i$-strong for every $i\in[t]$?
	\end{problem}
	
	K\"uhn, Osthus and Townsend~\cite{KOT} answered
	Problem~\ref{prob:thomassen} affirmatively, obtaining
	a bound of $O(k^7t^4)$ when $k_1=\cdots=k_t=k$.
	Let $f_t(k_1,\ldots,k_t)$ be the least connectivity
	threshold in Problem~\ref{prob:thomassen}.
	Gir\~ao and Letzter~\cite{GL} subsequently proved
	that there exists an absolute constant $C>0$
	such that every $Ckt$-strong tournament admits
	a partition into $t$ strongly $k$-connected
	subtournaments. They asked the following question.
	
	\begin{question}[{\cite[Question~5.1]{GL}}]
		\label{ques:unequal}
		Let $k_1,\ldots,k_t$ be positive integers.
		Is it true that
		$f_t(k_1,\ldots,k_t)=O(k_1+\cdots+k_t)$?
	\end{question}
	
	A natural strengthening of this problem is to require strong connectivity also across the partition. For pairwise disjoint subsets $V_1,\ldots,V_t$ of $V(D)$, let $D[V_1,\ldots,V_t]$ denote the digraph on $\bigcup_{i=1}^tV_i$ whose arcs are precisely those of $D$ joining distinct parts. Kim, K\"uhn and Osthus~\cite{KKO} proved that every $10^9k^6\log_2(2k)$-strong tournament $T$ admits a partition $V_1,V_2$ such that $T[V_1]$, $T[V_2]$ and $T[V_1,V_2]$ are all $k$-strong. Gir\~ao and Letzter~\cite{GL} asked whether a linear connectivity bound suffices for such a partition.
	\begin{question}[{\cite[Question~5.3]{GL}}]\label{ques:cross}
		Does there exist an absolute constant $c>0$ such that, for every positive integer $k$, every $ck$-strong tournament $T$ admits a partition $V_1,V_2$ for which $T[V_1]$, $T[V_2]$ and $T[V_1,V_2]$ are all $k$-strong?
	\end{question}
	
	For a vertex $v$ of $D$, let $N_D^+(v)$ and $N_D^-(v)$ denote its out- and in-neighbourhoods, respectively. Two distinct vertices are called non-neighbours if neither possible arc between them belongs to $D$. Write $\delta(D):=\min_{v\in V(D)}|N_D^+(v)\cup N_D^-(v)|$. Thus, $\delta(D)\ge|D|-\ell$ means that every vertex has at most $\ell-1$ non-neighbours. Extending the setting of Kang and Kim~\cite{KangKim2020}, Qi, Yan and Zhou~\cite{QYZ} proved that every $10^7k(k+\ell)^2\log_2(2k\ell)$-strong digraph $D$ of order $n$ satisfying $\delta(D)\ge n-\ell$ contains disjoint sets $V_1,V_2$ of any prescribed orders $a_1,a_2\ge n/20$, provided that $a_1+a_2\le n$, such that $D[V_1]$, $D[V_2]$ and $D[V_1,V_2]$ are all $k$-strong. They also posed the following conjecture in the first version of their preprint.
	\begin{conjecture}[{\cite[Conjecture~4.1]{QYZ}}]\label{conj:qyz}
		There exists an absolute constant $c>0$ such that, for all positive integers $k,t,\ell$ with $t\ge2$, every $ckt\ell$-strong digraph $D$ satisfying $\delta(D)\ge|D|-\ell$ admits a partition $V_1,\ldots,V_t$ such that each of $D[V_1],\ldots,D[V_t]$ and $D[V_1,\ldots,V_t]$ is $k$-strong.
	\end{conjecture}
	
	Motivated by these problems, we prove the following.
	\begin{theorem}\label{thm:main}
		Let $t\ge2$ and let $k_1,\ldots,k_t,\ell$ be positive integers. Let $s=\sum_{i=1}^t k_i$. Let $D$ be a $100(s+\ell)$-strong digraph satisfying $\delta(D)\ge|D|-\ell$. Then $V(D)$ admits a partition $V_1,\ldots,V_t$ such that
		\begin{enumerate}
			\item[\textup{(i)}] $D[V_i]$ is $k_i$-strong for each $i\in[t]$;
			\item[\textup{(ii)}] $D[V_1,\ldots,V_t]$ is $s$-strong.
		\end{enumerate}
	\end{theorem}

	For tournaments, taking $\ell=1$ gives $f_t(k_1,\ldots,k_t)\le150s$, answering Question~\ref{ques:unequal}, while taking additionally $t=2$ and $k_1=k_2=k$ answers Question~\ref{ques:cross}. If $k_1=\cdots=k_t=k$, then $100(kt+\ell)\le200kt\ell$ and $s=kt\ge k$, so Theorem~\ref{thm:main} proves Conjecture~\ref{conj:qyz}.
	
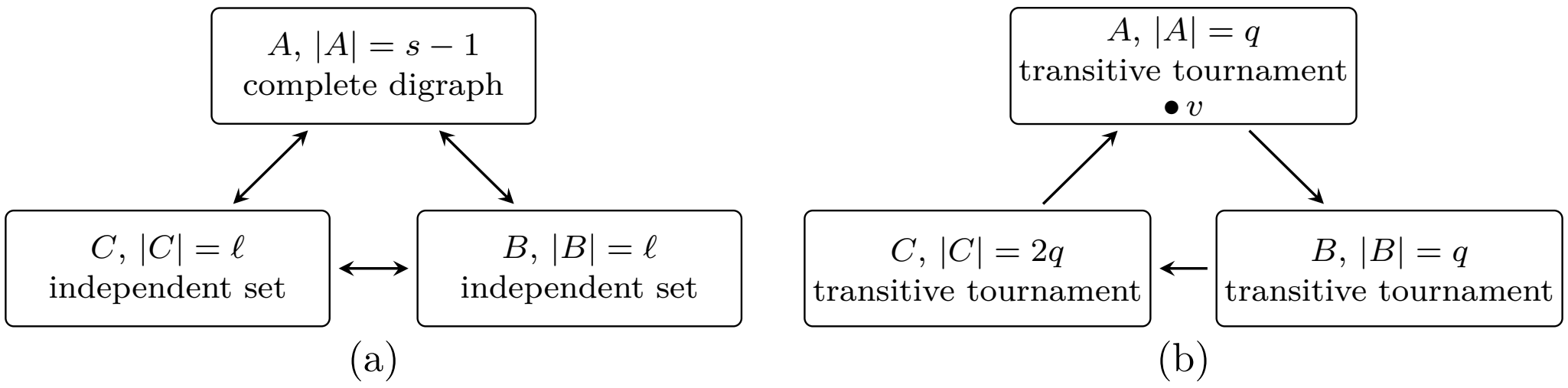
\begin{figure}[htbp]
		\centering
		\begin{tikzpicture}[
			block/.style={draw,rounded corners=2pt,align=center,
				minimum width=28mm,minimum height=10mm,
				inner sep=2pt,font=\scriptsize,line width=.45pt},
			link/.style={>=stealth,line width=.65pt,
				shorten >=2pt,shorten <=2pt}
			]
			\begin{scope}
				\node[block] (A1) at (0,1.1)
				{$A$, $|A|=s-1$\\ complete digraph};
				\node[block] (C1) at (-1.78,-.65)
				{$C$, $|C|=\ell$\\ independent set};
				\node[block] (B1) at (1.78,-.65)
				{$B$, $|B|=\ell$\\ independent set};
				\draw[link,<->] (A1) -- (B1);
				\draw[link,<->] (B1) -- (C1);
				\draw[link,<->] (C1) -- (A1);
				\node[font=\small] at (0,-1.45) {(a)};
			\end{scope}
			\begin{scope}[xshift=7cm]
				\node[block] (A2) at (0,1.1)
				{$A$, $|A|=q$\\ transitive tournament\\[-1pt] $\bullet\,v$};
				\node[block] (C2) at (-1.78,-.65)
				{$C$, $|C|=2q$\\ transitive tournament};
				\node[block] (B2) at (1.78,-.65)
				{$B$, $|B|=q$\\ transitive tournament};
				\draw[link,->] (A2) -- (B2);
				\draw[link,->] (B2) -- (C2);
				\draw[link,->] (C2) -- (A2);
				\node[font=\small] at (0,-1.45) {(b)};
			\end{scope}
		\end{tikzpicture}
		\captionsetup{justification=centering}
		\caption{Two counterexamples. Each arrow represents all arcs in the indicated direction(s) between the corresponding vertex sets.}
		\label{fig:obstructions}
	\end{figure}

	The connectivity bound in Theorem~\ref{thm:main} is optimal up to an absolute constant factor. To see this, let $t=2$, $s=k_1+k_2$, and let $D$ be the digraph shown in Figure~\ref{fig:obstructions}(a). Clearly, $\delta(D)=|D|-\ell$. Deleting fewer than $s+\ell-1$ vertices leaves either a vertex of $A$ or vertices in both $B$ and $C$. In either case, the remaining digraph is strong, so $D$ is $(s+\ell-1)$-strong. For any partition $V_1,V_2$ of $V(D)$, if $D[V_1,V_2]$ is $s$-strong, then $D[V_1,V_2]-A$ is strong, since $|A|=s-1$. Every path in $D[V_1,V_2]-A$ alternates between $B$ and $C$ as well as between $V_1$ and $V_2$. Thus $B$ and $C$ must be contained in different parts. Since $|A|=k_1+k_2-1$, there exists $i\in\{1,2\}$ such that $|A\cap V_i|<k_i$. Every vertex of the nonempty set $V_i\setminus A$ has only $|A\cap V_i|$ out-neighbours in $V_i$, so $D[V_i]$ is not $k_i$-strong. Consequently, no partition satisfies both \textup{(i)} and \textup{(ii)} of Theorem~\ref{thm:main}.
	
	In fact, we prove the following stronger result.
	\begin{theorem}\label{thm:strong}
		Let $t\ge2$ and let $k_1,\ldots,k_t,\ell$ be positive integers. Let $s=\sum_{i=1}^t k_i$. Let $D$ be a $100(s+\ell)$-strong digraph satisfying $\delta(D)\ge|D|-\ell$. Then $V(D)$ admits a partition $V_1,\ldots,V_t$ such that
		\begin{enumerate}
			\item[\textup{(i)}] $D[V_i]$ is $k_i$-strong for each $i\in[t]$;
			\item[\textup{(ii)}] $D[X_1,X_2]$ is $s$-strong for every pair of disjoint sets $X_1,X_2\subseteq V(D)$ with $V_1\subseteq X_1$ and $V_2\subseteq X_2$.
		\end{enumerate}
	\end{theorem}
	
	Theorem~\ref{thm:main} follows directly from
	Theorem~\ref{thm:strong}.
	Let $V_1,\ldots,V_t$ be the partition given by
	Theorem~\ref{thm:strong}, and let
	$X_1=V_1$ and $X_2=\bigcup_{i=2}^t V_i$.
	By Theorem~\ref{thm:strong}\textup{(ii)},
	$D[X_1,X_2]$ is $s$-strong.
	Since $D[X_1,X_2]$ is a spanning subdigraph of
	$D[V_1,\ldots,V_t]$, the latter is also $s$-strong.
	Moreover, each $D[V_i]$ is $k_i$-strong by
	Theorem~\ref{thm:strong}\textup{(i)}.
	Thus Theorem~\ref{thm:main} holds, and it remains
	to prove Theorem~\ref{thm:strong}.
	
	One may further require the parts to have prescribed orders and to contain prescribed vertex sets. Qi, Yan and Zhou~\cite[Conjecture~4.2]{QYZ} posed the following conjecture.
	\begin{conjecture}\label{prescribed set}
		There exists an absolute constant $c>0$ with the following property. Let $k,t,\ell,m,n,q,a_1,\ldots,a_t$ be positive integers with $t,m\ge2$, $\sum_{i\in[t]}a_i\le n$ and $a_i\ge n/(10tm)$ for each $i\in[t]$. Suppose that $D$ is a $(ckt\ell m)$-strong digraph of order $n$ with $\delta(D)\ge n-\ell$, and $Q_1,\ldots,Q_t\subseteq V(D)$ are pairwise disjoint sets with $|Q_i|\le q$ for each $i\in[t]$. Then there exist pairwise disjoint sets $W_1,\ldots,W_t\subseteq V(D)$ such that
		\begin{enumerate}
			\item[\textup{(i)}] $Q_i\subseteq W_i$ for each $i\in[t]$;
			\item[\textup{(ii)}] each of $D[W_1],\ldots,D[W_t]$ and $D[W_1,\ldots,W_t]$ is $k$-strong;
			\item[\textup{(iii)}] $|W_i|=a_i$ for each $i\in[t]$.
		\end{enumerate}
	\end{conjecture}
	
	This conjecture is false even for tournaments and two parts of equal order. Indeed, let $c>0$ be arbitrary and choose an integer $q\ge\max\{2,4c\}$. Let $k=\ell=1$, $t=m=2$, $n=4q$ and $a_1=a_2=2q$. Let $T$ be the tournament shown in Figure~\ref{fig:obstructions}(b). Deleting fewer than $q$ vertices leaves all three sets $A,B,C$ nonempty, and hence the remaining tournament is strong. Thus $T$ is $q$-strong. Clearly, $\delta(T)=n-1$ and $q\ge ckt\ell m$. Let $v\in A$ be the vertex with no out-neighbour in $A$, and let $Q_1=\{v\}$ and $Q_2=B$. Clearly, $|Q_i|\le q$ and $a_i=n/2\ge n/(10tm)$ for $i\in\{1,2\}$, and $a_1+a_2=n$. For any disjoint sets $W_1,W_2$ satisfying \textup{(i)} and \textup{(iii)} of Conjecture~\ref{prescribed set}, the vertex $v$ has no out-neighbour in $W_1$, since all its out-neighbours belong to $B\subseteq W_2$. Thus $T[W_1]$ is not $1$-strong, disproving the conjecture.
	
	\medskip
	\noindent\textbf{Outline of the proof.}
	Section~\ref{sec:notation} introduces the notation
	and auxiliary lemmas used in Section~\ref{sec:proof}.
	In Section~\ref{sec:proof}, we use a weighted matching
	to replace long connecting paths and a probabilistic
	argument to construct the required partition.
	
	\section{Notation and Preliminaries}\label{sec:notation}
	For $v\in V(D)$ and $\nu\in\{+,-\}$, let $d_D^\nu(v)=|N_D^\nu(v)|$. For $J\subseteq V(D)$, let $N_{D,J}^\nu(v)=N_D^\nu(v)\cap J$ and $d_{D,J}^\nu(v)=|N_{D,J}^\nu(v)|$. When no confusion arises, we omit $D$ from the subscripts. Let $\delta^\nu(D)=\min_{v\in V(D)}d_D^\nu(v)$ and $\delta^0(D)=\min\{\delta^+(D),\delta^-(D)\}$.
	
	For disjoint vertex sets $A,B\subseteq V(D)$, write $A\to B$ if every vertex of $A$ sends an arc to every vertex of $B$. If $A=\{u\}$ or $B=\{v\}$, we write $u\to B$ or $A\to v$, respectively.
	
	All paths are directed, and the order of a path is the number of its vertices. Two paths are disjoint if they have no common vertex. For disjoint sets $A,B\subseteq V(D)$ of order $p$, an \textbf{$(A,B)$-path family} is a collection of $p$ pairwise vertex-disjoint paths whose initial vertices form $A$ and whose terminal vertices form $B$. Such a family is \textbf{minimal} if it covers the fewest vertices among all $(A,B)$-path families in $D$. For a path family $\mathcal P$, let $V(\mathcal P)=\bigcup_{P\in\mathcal P}V(P)$.
	
	We use $\mathbb P$ and $\mathbb E$ to denote probability and expectation, respectively.
	
	\subsection{Basic tools}
	We use the following consequence of Menger's theorem~\cite{BJG}.
	
	\begin{lemma}[\cite{BJG}]\label{lem:menger}
		Let $D$ be a $k$-strong digraph, and let
		$A,B\subseteq V(D)$ be disjoint sets of order $k$.
		Then $D$ contains an $(A,B)$-path family.
	\end{lemma}

	We also use Egerv\'ary's weighted matching theorem
	and Markov's inequality in the following forms.
	\begin{theorem}[{\cite{Frank}}]
		\label{thm:weighted-matching}
		Let $G$ be a bipartite graph with a perfect matching,
		and let $c\colon E(G)\to\mathbb Z_{\ge0}$.
		For each matching $M$ of $G$, let
		$c(M)=\sum_{e\in M}c(e)$.
		If $M$ is a perfect matching of $G$ with
		maximum $c(M)$, then there exists a function
		$f\colon V(G)\to\mathbb Z$ such that
		$f(u)+f(v)\ge c(uv)$ for every edge $uv$ of $G$,
		with equality whenever $uv\in M$.
	\end{theorem}

	\begin{lemma}[Markov's inequality; \cite{AS}]
		\label{lem:markov}
		If $X$ is a nonnegative random variable with
		finite expectation and $a>0$, then
		$\mathbb P(X\ge a)\le \mathbb E X/a$.
	\end{lemma}
	Let $Y$ be a sum of independent Bernoulli random
	variables with mean $\mu$, and let $r$ be a
	positive integer. Since $Y$ is integer-valued, the events
	$\{Y<r\}$, $\{Y\le r-1\}$, and
	$\{e^{-2Y}\ge e^{-2(r-1)}\}$ coincide.
	Applying Lemma~\ref{lem:markov} with $X:=e^{-2Y}$
	and threshold $a:=e^{-2(r-1)}$, we obtain
	\[
	\mathbb P(Y<r)
	=\mathbb P(e^{-2Y}\ge e^{-2(r-1)})
	\le e^{2(r-1)}\mathbb E e^{-2Y}.
	\]
	For each Bernoulli summand $Z$ of $Y$, we have
	\[
	\begin{aligned}
		\mathbb E e^{-2Z}
		=e^0\mathbb P(Z=0)+e^{-2}\mathbb P(Z=1)=1-\mathbb P(Z=1)+e^{-2}\mathbb P(Z=1)=1-(1-e^{-2})\mathbb E Z,
	\end{aligned}
	\]
	where $\mathbb E Z=\mathbb P(Z=1)$.
	Since $e^2>7$ and $1-x\le e^{-x}$ for every
	real number $x$, we obtain
	\[
	\mathbb E e^{-2Z}
	=1-(1-e^{-2})\mathbb E Z
	\le 1-6/7\mathbb E Z
	\le e^{-6\mathbb E Z/7}.
	\]
	By independence of the Bernoulli summands, we have
	\[
	\begin{aligned}
		\mathbb E e^{-2Y}
		=\mathbb E e^{-2\sum Z}
		=\mathbb E\prod e^{-2Z}
		=\prod\mathbb E e^{-2Z}\le\prod e^{-6\mathbb E Z/7}
		=e^{-6/7\sum\mathbb E Z}
		=e^{-6\mu/7}.
	\end{aligned}
	\]
	Consequently,
	\begin{equation}\label{eq:tail}
		\mathbb P(Y<r)\le e^{2(r-1)}\mathbb E e^{-2Y}
		\le e^{2(r-1)-6\mu/7}.
	\end{equation}

	\subsection{Small almost dominating sets}
	A set $S\subseteq V(D)$ is \textbf{in-dominating}
	in a digraph $D$ if every vertex outside $S$ has
	an out-neighbour in $S$, and \textbf{out-dominating}
	if every vertex outside $S$ has an in-neighbour in $S$.
	We call $S$ \textbf{almost in-dominating} or
	\textbf{almost out-dominating} if the corresponding
	condition holds for all but a small subset of
	vertices outside $S$.
	We prove the following lemma.
	\begin{lemma}\label{lem:domination}
		Let $G$ be a digraph of order $n$ with
		$\delta(G)\ge n-\ell$. Then for every vertex
		$x\in V(G)$ with $d_G^+(x)=d_0\ge4\ell$,
		there exist a vertex set $A_0\subseteq V(G)$
		containing $x$ and a vertex $a\in V(G)\setminus A_0$
		satisfying the following properties:
		\begin{enumerate}
			\item[\textup{(i)}] $|A_0|\le3$ and $A_0\to a$;
			\item[\textup{(ii)}] at most $d_0/4+4(\ell-1)$
			vertices outside $A_0\cup\{a\}$ have no
			out-neighbour in $A_0$.
		\end{enumerate}
		Dually, for every vertex $y\in V(G)$ with
		$d_G^-(y)=d_0\ge4\ell$, there exist a vertex set
		$B_0\subseteq V(G)$ containing $y$ and a vertex
		$b\in V(G)\setminus B_0$ satisfying the following
		properties:
		\begin{enumerate}
			\item[\textup{(i$'$)}] $|B_0|\le3$ and $b\to B_0$;
			\item[\textup{(ii$'$)}] at most $d_0/4+4(\ell-1)$
			vertices outside $B_0\cup\{b\}$ have no
			in-neighbour in $B_0$.
		\end{enumerate}
	\end{lemma}
	
	\begin{proof}
		It suffices to prove \textup{(i)} and \textup{(ii)},
		as \textup{(i$'$)} and \textup{(ii$'$)} follow
		by reversing all arcs.
		Let $G_0$ be the spanning subdigraph of $G$
		obtained by deleting exactly one of the arcs
		$uv$ and $vu$ whenever both are present in $G$,
		while retaining all arcs leaving $x$.
		Thus $\delta(G_0)=\delta(G)\ge n-\ell$ and
		$d_{G_0}^+(x)=d_0$.
		
		We first show that for every $U\subseteq V(G_0)$
		with $|U|>\ell$, there exists a vertex $v\in U$
		such that
		\begin{equation}\label{eq:positive-outdegree}
			1\le d_{G_0[U]}^+(v)\le (|U|+\ell-1)/2.
		\end{equation}
		Indeed, let $Z=\{u\in U:d_{G_0[U]}^+(u)=0\}$.
		Since $Z$ is independent and $\delta(G_0)\ge n-\ell$,
		we have $|Z|\le\ell<|U|$.
		Choose a vertex $v\in U$ of minimum positive
		out-degree in $G_0[U]$.
		By the choice of $v$ and the definition of $Z$,
		we have
		\[
		\begin{aligned}
			(|U|-|Z|)d_{G_0[U]}^+(v)
			\le |A(G_0[U])|
			\le \binom{|U|}{2}-\binom{|Z|}{2}=(|U|-|Z|)(|U|+|Z|-1)/2.
		\end{aligned}
		\]
		Since $|Z|\le\ell$, we obtain
		$1\le d_{G_0[U]}^+(v)
		\le (|U|+|Z|-1)/2
		\le (|U|+\ell-1)/2$,
		which proves \eqref{eq:positive-outdegree}.
		
		Let $A_1=\{x\}$ and $W_1=N_{G_0}^+(x)$.
		Since $|W_1|=d_0\ge4\ell$, by
		\eqref{eq:positive-outdegree}, there exists
		a vertex $v_1\in W_1$ with
		$1\le d_{G_0[W_1]}^+(v_1)\le(d_0+\ell-1)/2$.
		Let $A_2=A_1\cup\{v_1\}$ and
		$W_2=W_1\cap N_{G_0}^+(v_1)$.
		Then $1\le |W_2|=d_{G_0[W_1]}^+(v_1)
		\le(d_0+\ell-1)/2$.
		If $|W_2|\le\ell$, let $A_0=A_2$ and $W=W_2$.
		Then $1\le |W|\le\ell\le d_0/4$.
		Otherwise, by \eqref{eq:positive-outdegree},
		there exists a vertex $v_2\in W_2$ with
		$1\le d_{G_0[W_2]}^+(v_2)\le(|W_2|+\ell-1)/2$.
		Let $A_0=A_2\cup\{v_2\}$ and
		$W=W_2\cap N_{G_0}^+(v_2)$. Then
		\[
		1\le |W|=d_{G_0[W_2]}^+(v_2)
		\le (|W_2|+\ell-1)/2
		\le (d_0+3(\ell-1))/4.
		\]
		In either case, $x\in A_0$, $|A_0|\le3$,
		$W=\bigcap_{u\in A_0}N_{G_0}^+(u)$ and
		$1\le |W|\le(d_0+3(\ell-1))/4$.
		Choose $a\in W$. Then
		$a\notin A_0$ and $A_0\to a$ in $G_0$
		and hence in $G$. This proves \textup{(i)}.
		
		Let $E=\{v\in V(G)\setminus(A_0\cup\{a\}):
		N_G^+(v)\cap A_0=\emptyset\}$.
		For every $v\in E\setminus W$, since $v\notin W$,
		there exists $u\in A_0$ with $uv\notin A(G_0)$.
		Since $v\in E$, we also have $vu\notin A(G_0)$.
		Thus $v$ is a non-neighbour of $u$ in $G_0$.
		Since $\delta(G_0)\ge n-\ell$ and $|A_0|\le3$,
		we have
		$|E|\le |W|+|A_0|(\ell-1)
		\le (d_0+3(\ell-1))/4+3(\ell-1)
		\le d_0/4+4(\ell-1)$,
		which proves \textup{(ii)}.
	\end{proof}

	\subsection{Minimal path families}
	
	The following lemma provides an integer interval
	representation of a minimal path family.
	
	\begin{lemma}\label{lem:levels}
		Let $\mathcal P$ be a minimal $(A,B)$-path family
		in a digraph $H$, and let
		$W_0=V(H)\setminus V(\mathcal P)$.
		Then there exist two functions
		$a,b\colon V(H)\to\mathbb Z$ satisfying the
		following properties:
		\begin{enumerate}
			\item[\textup{(i)}] $b(v)\ge a(v)+1$ for every
			$v\in V(H)$, with equality for every $v\in W_0$;
			\item[\textup{(ii)}] $a(v)\le b(u)$ for every
			arc $uv$ of $H$, with equality whenever
			$uv$ belongs to a path of $\mathcal P$.
		\end{enumerate}
	\end{lemma}
	
	\begin{proof}
		To apply Theorem~\ref{thm:weighted-matching},
		we first construct a bipartite graph $F$ with
		bipartition $(X,Y)$, a function
		$c\colon E(F)\to\mathbb Z_{\ge0}$, and a perfect
		matching $M$ of $F$ with maximum $c(M)$. 
		For each vertex $v\in V(H)$, put $v$ in $X$
		and a copy $v'$ of $v$ in $Y$.
		For each arc $uv$ of $H$, add an edge $uv'$,
		and for each vertex $v\in V(H)$, add an edge $vv'$.
		For each $u\in A$, add a new vertex to $X$
		adjacent only to $u'$, and for each $v\in B$,
		add a new vertex to $Y$ adjacent only to $v$.
		Let $\widetilde A$ and $\widetilde B$ denote the
		sets of vertices added to $X$ and $Y$, respectively
		(see Figure~\ref{fig:construction-F}).

		\begin{figure}[htbp]
			\centering
			\resizebox{0.35\linewidth}{!}{%
				\begin{tikzpicture}[
					copyedge/.style={gray, line width=0.8pt},
					arcedge/.style={blue!75!black, line width=0.9pt},
					auxedge/.style={red!80!black, line width=0.9pt}
					]
					% The two vertex classes and their five blocks.
					\draw[thick,rounded corners=5pt] (0,0) rectangle (1,-6.5);
					\draw[thick,rounded corners=5pt] (5.5,0) rectangle (6.5,-6.5);
					\foreach \i in {1,2,3,4}{
						\draw (0,{-1.3*\i}) -- (1,{-1.3*\i});
						\draw (5.5,{-1.3*\i}) -- (6.5,{-1.3*\i});
					}
					\foreach \i in {1,...,5}{
						\pgfmathsetmacro{\h}{-1.3*(\i-1)}
						\coordinate (L-\i-1) at (0.5,{\h-0.3});
						\coordinate (L-\i-2) at (0.5,{\h-1});
						\coordinate (R-\i-1) at (6,{\h-0.3});
						\coordinate (R-\i-2) at (6,{\h-1});
					}
					
					% Edges vv' of weight one.
					\foreach \i in {1,2,3,4}{
						\foreach \j in {1,2}{
							\draw[copyedge] (L-\i-\j) -- (R-\i-\j);
						}
					}
					
					% Illustrative edges corresponding to arcs of H.
					\draw[arcedge] (L-1-1) -- (R-3-1);
					\draw[arcedge] (L-3-1) -- (R-2-1);
					\draw[arcedge] (L-4-1) -- (R-2-2);
					
					% Auxiliary edges of weight zero.
					\foreach \j in {1,2}{
						\draw[auxedge] (L-5-\j) -- (R-1-\j);
						\draw[auxedge] (L-2-\j) -- (R-5-\j);
					}
					
					% Vertices and omitted vertices.
					\foreach \i in {1,...,5}{
						\foreach \j in {1,2}{
							\fill (L-\i-\j) circle (2.1pt);
							\fill (R-\i-\j) circle (2.1pt);
						}
						\foreach \d in {0.52,0.65,0.78}{
							\fill (0.5,{-1.3*(\i-1)-\d}) circle (0.75pt);
							\fill (6,{-1.3*(\i-1)-\d}) circle (0.75pt);
						}
					}
					
					% Labels of the blocks.
					\node[left] at (0,-0.65) {$A$};
					\node[left] at (0,-1.95) {$B$};
					\node[left] at (0,-3.25) {$V(\mathcal P)\setminus(A\cup B)$};
					\node[left] at (0,-4.55) {$W_0$};
					\node[left] at (0,-5.85) {$\widetilde A$};
					\node[right] at (6.5,-5.85) {$\widetilde B$};
					
					\node[below] at (0.5,-6.5) {$X$};
					\node[below] at (6,-6.5) {$Y$};
				\end{tikzpicture}%
			}
			\captionsetup{justification=centering}
			\caption{Construction of $F$. The blue edges $uv'$
				represent arcs $uv$ of $H$, and the red edges join
				$\widetilde A$ to the copy of $A$ and $B$ to
				$\widetilde B$. Only some of the edges are shown.}
			\label{fig:construction-F}
		\end{figure}
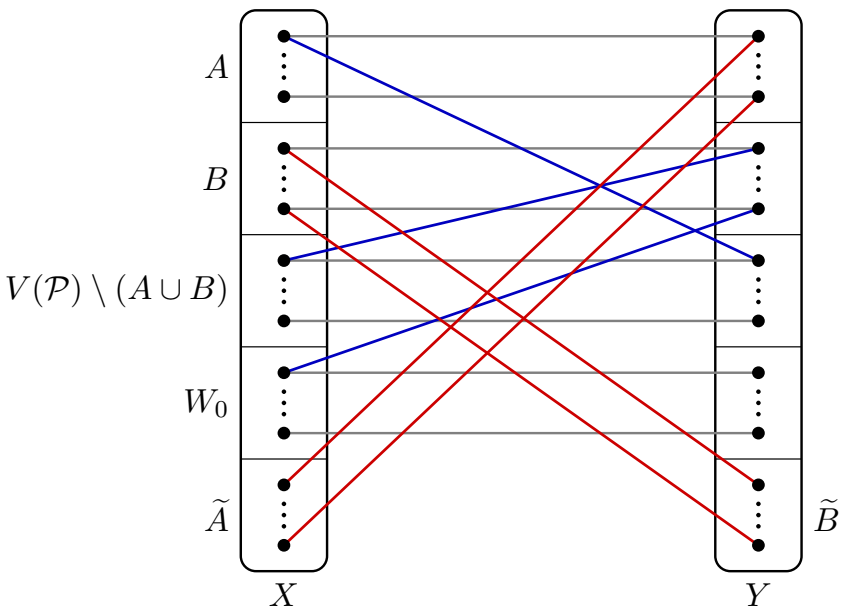
		Let $c(vv')=1$ for every $v\in V(H)$ and
		$c(e)=0$ for every other edge $e\in E(F)$.
		For each matching $M$ of $F$, let
		$c(M)=\sum_{e\in M}c(e)$. Let $M$ consist of the edges $uv'$ corresponding
		to the arcs $uv$ of the paths in $\mathcal P$,
		the edges $ww'$ for $w\in W_0$, and all edges
		incident with vertices in
		$\widetilde A\cup\widetilde B$.
		By construction, $M$ is a perfect matching of
		$F$ with $c(M)=|W_0|$.

		We next show that $c(M')\le c(M)$ for every
		perfect matching $M'$ of $F$.
		Let $M'$ be an arbitrary perfect matching of $F$,
		and let $H'$ be the spanning subdigraph of $H$ with
		\[
		A(H')=\{uv\in A(H):uv'\in M'\}.
		\]
		By the construction of $F$, we have
		$d_{H'}^-(v)=0$ and $d_{H'}^+(v)=1$ for every
		$v\in A$, and $d_{H'}^-(v)=1$ and $d_{H'}^+(v)=0$
		for every $v\in B$.
		For every vertex $v\in V(H)\setminus(A\cup B)$,
		if $vv'\in M'$, then $v$ is isolated in $H'$;
		otherwise, $d^-_{H'}(v)=d^+_{H'}(v)=1$.
		Hence $H'$ consists of an $(A,B)$-path family
		$\mathcal P'$, together with possibly some directed
		cycles and isolated vertices.
		Since $c(M')$ is precisely the number of edges
		$vv'$ in $M'$, there are exactly $c(M')$ isolated
		vertices in $H'$.
		By the minimality of $\mathcal P$, we have
		$|H|-|W_0|=|V(\mathcal P)|
		\le |V(\mathcal P')|\le |H|-c(M').$
		Consequently, $c(M')\le |W_0|=c(M)$.
		As $M'$ was arbitrary, $M$ is a maximum-weight
		perfect matching of $F$.
		
		By Theorem~\ref{thm:weighted-matching}, there exists
		a function $f\colon V(F)\to\mathbb Z$ such that
		$f(u)+f(v)\ge c(uv)$ for every edge $uv$ of $F$,
		with equality whenever $uv\in M$.
		For each $v\in V(H)$, let $a(v)=-f(v')$
		and $b(v)=f(v)$.
		
		Since $c(vv')=1$ for every $v\in V(H)$, we have
		\[
		b(v)-a(v)=f(v)+f(v')\geq c(vv')=1,
		\]
		with equality for every $v\in W_0$, since
		$vv'\in M$. This proves \textup{(i)}.
		
		Similarly, for every arc $uv$ of $H$, since
		$c(uv')=0$, we have
		\[
		b(u)-a(v)=f(u)+f(v')\ge0,
		\]
		with equality whenever $uv$ belongs to a path
		of $\mathcal P$, since $uv'\in M$.
		This proves \textup{(ii)}.
	\end{proof}

	\subsection{Selection and sampling}
	
	The following lemma allows us to select many
	disjoint sets while retaining at least half of
	each prescribed set outside their union.
	\begin{lemma}\label{lem:half}
		Let $C_1,\ldots,C_m$ be pairwise disjoint finite sets,
		and let $S_1,\ldots,S_h$ be arbitrary finite sets.
		Then there exists $J\subseteq[m]$ with
		$|J|\ge(m-h)/2$ such that
		$\left|S_j\cap\bigcup\nolimits_{i\in J}C_i\right|
		\le |S_j|/2$ for every $j\in [h]$.
	\end{lemma}
	\begin{proof}
		We use a simple linear-algebraic argument. For each $i\in[m]$, let
		$z_i=(|C_i\cap S_1|,\ldots,|C_i\cap S_h|)
		\in\mathbb R^h$.
		Choose real numbers $x_1,\ldots,x_m\in[-1,1]$
		such that $\sum_{i=1}^m x_i z_i=0$ and as many
		$x_i$ as possible belong to $\{-1,1\}$.
		Such a choice exists since $x_i=0$ for every
		$i\in[m]$ satisfies the equality.
		
		Let $I=\{i\in[m]:-1<x_i<1\}$.
		We claim that $|I|\le h$.
		Suppose to the contrary that $|I|>h$.
		Since $\mathbb R^h$ has dimension $h$ and
		$z_i\in\mathbb R^h$ for every $i\in I$,
		the vectors $z_i$, $i\in I$, are linearly dependent.
		Hence there exist real numbers $y_i$, $i\in I$,
		not all zero, such that $\sum_{i\in I}y_i z_i=0$.
		Since $-1<x_i<1$ for every $i\in I$ and the
		$y_i$ are not all zero, there exists a largest
		$\varepsilon>0$ such that
		$x_i+\varepsilon y_i\in[-1,1]$ for every $i\in I$.
		By the choice of $\varepsilon$, we have
		$x_i+\varepsilon y_i\in\{-1,1\}$ for at least
		one $i\in I$.
		Replacing $x_i$ by $x_i+\varepsilon y_i$ for
		every $i\in I$ and leaving the other coefficients
		unchanged, we obtain
		\[
		\sum\nolimits_{i\in I}(x_i+\varepsilon y_i)z_i
		+\sum\nolimits_{i\in[m]\setminus I}x_i z_i
		=\sum\nolimits_{i=1}^m x_i z_i
		+\varepsilon\sum\nolimits_{i\in I}y_i z_i=0.
		\]
		However, the number of coefficients belonging to
		$\{-1,1\}$ increases, contradicting the choice of
		$x_1,\ldots,x_m$. Thus $|I|\le h$.
		
		Let $J$ be a larger of the two index sets $\{i \in [m] : x_i = 1\}$ and $\{i \in [m] : x_i = -1\}$. Since exactly $m - |I|$ coefficients lie in $\{-1, 1\}$, we have
		$|J|\ge(m-|I|)/2\ge(m-h)/2$.
		
		Suppose first that $J = \{i \in [m] : x_i = 1\}$. Then $1 + x_i = 2$ for every $i \in J$, and $1 + x_i \ge 0$ for every $i \in [m]$. Using the relation $\sum_{i=1}^m x_i z_i = 0$ together with the pairwise disjointness of the sets $C_i$, we obtain for every $j \in [h]$ that
		\[
		\begin{aligned}
			2\left|S_j \cap \bigcup\nolimits_{i \in J} C_i\right|
			= \sum\nolimits_{i \in J} (1 + x_i)|C_i \cap S_j|
			\le \sum\nolimits_{i=1}^m (1 + x_i)|C_i \cap S_j| = \sum\nolimits_{i=1}^m |C_i \cap S_j|
			\le |S_j|.
		\end{aligned}
		\]
		
		If instead $J = \{i \in [m] : x_i = -1\}$, replacing $1 + x_i$ with $1 - x_i$ throughout the calculation above yields the same bound. This completes the proof. 
	\end{proof}

	The following lemma gives two sampling bounds
	that do not depend on the order of the digraph.
	
	\begin{lemma}\label{lem:sampling}
		Let $H$ be a digraph with $\delta(H)\ge |H|-\ell$,
		and let $W\subseteq V(H)$.
		Let $N,r$ be positive integers and
		$\nu\in\{+,-\}$ such that
		$d_{H,W}^\nu(v)\ge
		\max\{40N,\ell+|V(H)\setminus W|\}$
		for every $v\in V(H)$.
		Let $T$ be a random subset of $V(H)$ obtained
		by selecting each vertex independently with
		probability $q\in(0,1]$.
		Let $z=3Nq\ge1$ and $\eta=e^{2(r-1)-7z}$.
		Then the following hold:
		\begin{enumerate}
			\item[\textup{(i)}]
			$\mathbb P(\exists v\in V(H):
			d_{H,T\cap W}^\nu(v)<r)\le\eta/q$;
			\item[\textup{(ii)}]
			$\mathbb P(\exists v\in T:
			d_{H,T\cap W}^\nu(v)<r)\le\eta$.
		\end{enumerate}
	\end{lemma}
	\begin{proof}
		Let $n=|H|$ and let $v_1,\ldots,v_n$ be an ordering
		of $V(H)$ such that $d_1\le\cdots\le d_n$, where
		$d_j=d_{H,W}^\nu(v_j)$ for every $j\in[n]$.
		Let $p_j=\mathbb P(d_{H,T\cap W}^\nu(v_j)<r)$
		for every $j\in[n]$.
		Since the events $v_j\in T$ and
		$d_{H,T\cap W}^\nu(v_j)<r$ are independent,
		the probabilities in \textup{(i)} and \textup{(ii)}
		are at most $\sum\nolimits_{j=1}^n p_j$ and
		$q\sum\nolimits_{j=1}^n p_j$, respectively.
		Thus it suffices to show that
		$q\sum\nolimits_{j=1}^n p_j\le\eta$.
		
		For each $j\in[n]$, let
		$W_j=W\cap\{v_1,\ldots,v_j\}$ and $m=|W_j|$.
		Since $\delta(H)\ge n-\ell$ and
		$d_{H[W_j]}^\nu(v)\le d_j$ for every $v\in W_j$,
		we have $m(m-\ell)/2\le |A(H[W_j])|\le md_j$,
		and hence $m\le2d_j+\ell$.
		Using $d_j\ge\ell+|V(H)\setminus W|$, we obtain
		\[
		j=|W_j|+|\{v_1,\ldots,v_j\}\setminus W|
		\le m+|V(H)\setminus W|
		\le 2d_j+\ell+|V(H)\setminus W|\le3d_j.
		\]
		Thus $d_j\ge\max\{40N,j/3\}$ for every $j\in[n]$.
		
		Note that $\mathbb E[d_{H,T\cap W}^\nu(v_j)]=qd_j$.
		By \eqref{eq:tail}, we have
		$p_j\le e^{2(r-1)-6qd_j/7}$.
		Using $d_j\ge\max\{40N,j/3\}$ and $z=3Nq$,
		we obtain $p_j\le e^{2(r-1)-80z/7}$ for $j\le120N$
		and $p_j\le e^{2(r-1)-80z/7-2qk/7}$
		for $j=120N+k$ with $k\ge1$.
		Since $e^{2q/7}-1\ge2q/7$, we have
		\[
		q\sum\nolimits_{k=1}^\infty e^{-2qk/7}
		=q/(e^{2q/7}-1)\le7/2.
		\]
		Moreover, as $ze^{-4z}$ is decreasing on
		$[1,\infty)$, we have
		$(40z+7/2)e^{-31z/7}
		\le44ze^{-4z}\le44e^{-4}<1$.
		Consequently, summing over $j\in[n]$, we obtain
		\[
		\begin{aligned}
			q\sum\nolimits_{j=1}^n p_j
			&=q\sum\nolimits_{j\le120N}p_j
			+q\sum\nolimits_{j>120N}p_j
			\le e^{2(r-1)-80z/7}
			\left(40z+q\sum\nolimits_{k=1}^\infty e^{-2qk/7}\right)\\
			&\le (40z+7/2)e^{2(r-1)-80z/7}
			\le e^{2(r-1)-7z}=\eta.
		\end{aligned}
		\]
		This completes the proof.
	\end{proof}

	\section{Proof of Theorem~\ref{thm:strong}}\label{sec:proof}
	
	\begin{proof}
		\setcounter{proofstep}{0}
		Let $D$ satisfy the hypotheses of the theorem, and let
		$N=s+\ell$, $K=100N$ and $p=\lfloor5N/2\rfloor$.
		Thus $N\ge3$, $p\ge2s$ and $\delta^0(D)\ge K$.
		
		The proof proceeds in four steps.
		In Step~\ref{step:paths}, we construct small almost
		dominating sets and join their corresponding common
		neighbours by a minimal family of disjoint paths.
		In Step~\ref{step:reserve}, we replace the middle
		portions of long paths in this family to facilitate
		the subsequent random selection of vertex sets.
		In Step~\ref{step:allocation}, we randomly choose
		$t$ pairwise disjoint vertex sets outside the resulting
		paths and the almost dominating sets, so that the
		vertices of each chosen set can be connected through
		sufficiently many of these paths.
		In Step~\ref{step:partition}, we assign the paths,
		their end sets and all unassigned vertices to the
		$t$ parts and verify the two connectivity properties
		of Theorem~\ref{thm:strong}.

		\proofstep{Constructing almost dominating sets
			and minimal paths}{step:paths}
		
		Select $p$ vertices of smallest out-degree in $D$
		and then $p$ vertices of smallest in-degree in $D$
		among the remaining vertices. Label them
		$z_1,\ldots,z_{2p}$ in order of selection, and let
		$Z_0=\{z_1,\ldots,z_{2p}\}$.
		
		We construct $C_1,\ldots,C_{2p}$ inductively.
		Suppose that, for some $i\in[2p]$, pairwise
		disjoint sets $C_1,\ldots,C_{i-1}$ have already
		been chosen such that $|C_j|\le4$ and
		$C_j\cap Z_0=\{z_j\}$ for every $j<i$. Let $D_i=D-\left((Z_0\setminus\{z_i\})\cup
		\bigcup\nolimits_{j<i}C_j\right).$
		Since at most $2p-1+3(i-1)<8p$ vertices are
		deleted, we have $\delta^0(D_i)\ge K-8p\ge80N>4\ell$.
		Moreover, every vertex of $D_i$ has at most
		$\ell-1$ non-neighbours, so $\delta(D_i)\ge|D_i|-\ell$.
		If $i\le p$, we apply Lemma~\ref{lem:domination}\textup{(i)}
		with $G:=D_i$ and $x:=z_i$ to obtain
		$A_i\subseteq V(D_i)$ and $a_i\in V(D_i)\setminus A_i$
		such that $z_i\in A_i$, $|A_i|\le3$ and $A_i\to a_i$.
		Let $C_i=A_i\mathbin{\dot\cup}\{a_i\}$.
		If $i>p$, we apply Lemma~\ref{lem:domination}\textup{(i$'$)}
		with $G:=D_i$ and $y:=z_i$ to obtain
		$B_{i-p}\subseteq V(D_i)$ and
		$b_{i-p}\in V(D_i)\setminus B_{i-p}$
		such that $z_i\in B_{i-p}$, $|B_{i-p}|\le3$
		and $b_{i-p}\to B_{i-p}$.
		Let $C_i=B_{i-p}\mathbin{\dot\cup}\{b_{i-p}\}$.
		In either case, $z_i\in C_i\subseteq V(D_i)$
		and $|C_i|\le4$. By the definition of $D_i$,
		we have $C_i\cap Z_0=\{z_i\}$ and
		$C_i\cap C_j=\emptyset$ for every $j<i$.
		Repeating this step for $i=1,\ldots,2p$, we obtain
		pairwise disjoint sets $C_1,\ldots,C_{2p}$.
		Let
		\[
		S=\bigcup\nolimits_{i=1}^{2p}C_i,\quad
		A=\{a_i:i\in[p]\},\quad
		B=\{b_i:i\in[p]\}
		\quad\text{and}\quad
		H=D-(S\setminus(A\cup B)).
		\]
		Since
		$Z_0\subseteq\bigcup_{i=1}^p(A_i\cup B_i)
		=S\setminus(A\cup B)$,
		we have $V(H)\cap Z_0=\emptyset$.  By the choice of $z_1,\ldots,z_{2p}$, for every
		$v\in V(H)$ and $i\in[p]$, we have $d_D^+(z_i)\le d_D^+(v)$ and 
		$d_D^-(z_{p+i})\le d_D^-(v).$
		For $\nu\in\{+,-\}$, let
		\[d^\nu=\min_{v\in V(H)}d_D^\nu(v)\ge K=100N.\]
		Since each $D_i$ is an induced subdigraph of $D$,
		we obtain
		$d_{D_i}^+(z_i)\le d_D^+(z_i)\le d^+$ and $d_{D_{p+i}}^-(z_{p+i})\le d_D^-(z_{p+i})\le d^-$
		for every $i\in[p]$.
		Since $V(D)\setminus S\subseteq V(D_j)\setminus C_j$
		for every $j\in[2p]$, by Lemma~\ref{lem:domination}
		\textup{(ii)} and \textup{(ii$'$)}, we have, for every
		$i\in[p]$,
		\begin{equation}\label{eq:domination-counts}
			\begin{aligned}
				|\{v\in V(D)\setminus S:N_D^+(v)\cap A_i=\emptyset\}|
				&\le d^+/4+4(\ell-1),\\
				|\{v\in V(D)\setminus S:N_D^-(v)\cap B_i=\emptyset\}|
				&\le d^-/4+4(\ell-1).
			\end{aligned}
		\end{equation}

		Since $K=100N$, $p=\lfloor5N/2\rfloor$ and $|S|\le8p$,
		we have $K-|S|\ge100N-8p>p$, and hence
		$H$ is $p$-strong.
		As $|A|=|B|=p$, Lemma~\ref{lem:menger} gives
		an $(A,B)$-path family in $H$.
		Choose a minimal such family
		$\mathcal P=\{P_1,\ldots,P_p\}$, where $P_i$
		starts at $a_i$ for every $i\in[p]$.
		Relabelling the triples $(C_{p+i},B_i,b_i)$ if
		necessary, we may assume that $P_i$ ends at $b_i$.
		Since $V(H)\cap S=A\cup B$ and the paths are
		pairwise disjoint, we have
		$V(P_i)\cap S=\{a_i,b_i\}$ for every $i\in[p]$.

		\proofstep{Path replacement and degree estimates}{step:reserve}
		In this step, we replace the middle portions of long
		paths in $\mathcal P$ to obtain the properties required
		in Step~\ref{step:allocation}.
		To this end, let $a,b\colon V(H)\to\mathbb Z$ be as in
		Lemma~\ref{lem:levels}, and let
		$W_0=V(H)\setminus V(\mathcal P)$.
		Let
		\[
		b_0=\min_{v\in V(\mathcal P)}b(v)
		\quad\text{and}\quad
		a_0=\max_{v\in V(\mathcal P)}a(v).
		\]
		For each $i\in[p]$, write
		$P_i=v_{i,1}\cdots v_{i,m_i}$.
		By Lemma~\ref{lem:levels}\textup{(i)} and \textup{(ii)},
		we have $a(v_{i,j})+1\le b(v_{i,j})=a(v_{i,j+1})$
		for $1\le j<m_i$. Consequently,
		\begin{equation}\label{eq:path-levels}
			\begin{gathered}
				a(v_{i,j})\ge b(v_{i,1})+j-2
				\ge b_0+j-2
				\quad\text{for every }2\le j\le m_i,\\
				b(v_{i,j})\le a(v_{i,m_i})-(m_i-j-1)
				\le a_0-(m_i-j-1)
				\quad\text{for every }1\le j<m_i.
			\end{gathered}
		\end{equation}
		
		Let
		\[
		Q^+=\{w\in W_0:a(w)\le b_0\}
		\quad\text{and}\quad
		Q^-=\{w\in W_0:b(w)\ge a_0\}.
		\]
		Choose $u\in V(\mathcal P)$ with $b(u)=b_0$.
		By Lemma~\ref{lem:levels}\textup{(ii)}, every
		out-neighbour $v$ of $u$ in $H$ satisfies $a(v)\le b_0$.
		By \eqref{eq:path-levels}, at most two such out-neighbours lie on each path $P_i$ of $ \mathcal{P}$, and all remaining ones belong to $Q^+$.
		Since $|V(D)\setminus V(H)|=|S|-2p$, we have
		$|Q^+|\ge d_D^+(u)-(|S|-2p)-2p
		\ge d^+-|S|.$
		By symmetry, we obtain $|Q^-| \ge d^- - |S| $. Since $d^\nu \ge 100N$ and $|S|\leq 8p =8\lfloor5N/2\rfloor$, we obtain
		\begin{equation}\label{eq:Qsize}
			|Q^\nu| \ge d^\nu - |S| \ge 80N
			\quad\text{for every}\ \nu\in\{+,-\}.
		\end{equation}

		For every $v\in V(H)$ with $a(v)\ge b_0+2$
		and every $w\in Q^+$, by the definition of $Q^+$
		and Lemma~\ref{lem:levels}\textup{(i)}, we have
		$b(w)=a(w)+1\le b_0+1<a(v)$. By Lemma~\ref{lem:levels}\textup{(ii)},
		$wv\notin A(H)$, and hence $wv\notin A(D)$
		since $H$ is induced.
		Consequently, for every $v\in V(H)$,
		the preceding argument and its dual give
		\begin{equation}\label{eq:Q-directions}
			Q^+\cap N_D^-(v)=\emptyset
			\quad\text{if }a(v)\ge b_0+2,
			\qquad
			Q^-\cap N_D^+(v)=\emptyset
			\quad\text{if }b(v)\le a_0-2.
		\end{equation}

		Let $X$ consist of $S$ and the first and last
		three vertices of each $P_i$; if $m_i\le6$,
		include all vertices of $P_i$.
		Since the endpoints belong to $S$, we have
		$|X|\le|S|+4p\le12p\le30N$.
		With these preparations, the following claim
		gives a replacement for the path family $\mathcal P$.
		
		\begin{claim}\label{claim:replacement}
			There exist pairwise disjoint $a_i$--$b_i$ paths
			$R_i$, $i\in[p]$, with
			$V(R_i)\cap S=\{a_i,b_i\}$ for every $i\in[p]$,
			such that the set
			\[
			F=V(D)\setminus
			\left(S\cup\bigcup\nolimits_{i=1}^p V(R_i)\right)
			\]
			satisfies the following properties for each
			$\nu\in\{+,-\}$:
			\begin{enumerate}
				\item[\textup{(i)}]
				$X\cap F=\emptyset$ and $d_F^\nu(x)\ge25N$
				for every $x\in X$;
				
				\item[\textup{(ii)}]
				$Q^\nu\subseteq F$ and $d_F^\nu(v)\ge d^\nu-12p$
				for every $v\in F$;
				
				\item[\textup{(iii)}]
				For every $v\in V(D)\setminus(F\cup X)$,
				every neighbour of $v$ in $Q^+$ is an
				out-neighbour of $v$, and every neighbour
				of $v$ in $Q^-$ is an in-neighbour of $v$.
			\end{enumerate}
		\end{claim}
		
		\medskip
		\noindent\textit{Proof of Claim~\ref{claim:replacement}.}
		To replace the middle portions of long paths,
		we construct auxiliary paths avoiding $S$ and
		the first and last seven vertices of each $P_i$.
		Let
		\[
		Y=V(H)\setminus\bigcup\nolimits_{i=1}^p
		\{v_{i,j}:1\le j\le m_i,\ j\le7
		\text{ or }j\ge m_i-6\}.
		\]
		See Figure~\ref{fig:path-replacement}. By the definition of $Y$, we have
		$X\cap Y=\emptyset$ and $W_0\subseteq Y$.
		The set $V(D)\setminus Y$ consists of $S$ and
		at most twelve internal vertices from each $P_i$.
		Hence
		$|V(D)\setminus Y|\le|S|+12p\le20p\le50N$.
		Since $D$ is $100N$-strong, $D[Y]$ is
		$50N$-strong. Moreover,
		\begin{equation}\label{eq:Y-degree}
			d_Y^\nu(v)\ge50N
			\quad\text{for every }v\in V(D)
			\text{ and }\nu\in\{+,-\}.
		\end{equation}
		
		Let $R_i=P_i$ whenever $m_i\le14$.
		If some $m_i\ge15$, we construct the remaining
		paths $R_i$ as follows.
		By the definition of $Y$ and \eqref{eq:path-levels},
		we have $a_0-b_0\ge m_i-2\ge13$, and every
		$w\in Y\setminus W_0$ satisfies
		$a(w)\ge b_0+6$ and $b(w)\le a_0-6$.
		Consequently, every $w\in Y$ satisfying
		$a(w)\le b_0+3$ or $b(w)\ge a_0-3$ belongs to $W_0$.
		Since $b(w)=a(w)+1$ for every $w\in W_0$
		and $a_0-b_0\ge13$, we have
		\begin{equation}\label{eq:separation}
			\{w\in Y:a(w)\le b_0+3\}
			\cap\{w\in Y:b(w)\ge a_0-3\}=\emptyset.
		\end{equation}
		By the definitions of $Q^+$ and $Q^-$, $(\ref{eq:separation})$ implies $Q^+ \cap Q^- = \emptyset$.
		Since $|Q^+|,|Q^-|\ge80N$ by \eqref{eq:Qsize}
		and $D[Y]$ is $50N$-strong,
		Lemma~\ref{lem:menger} gives $50N$ pairwise
		disjoint paths from $Q^+$ to $Q^-$ in $D[Y]$.
		
		On each such path, let $v$ be the first vertex
		with $b(v)\ge a_0-3$ and $u$ the last vertex
		preceding $v$ with $a(u)\le b_0+3$.
		The vertex $v$ exists because the path ends in $Q^-$.
		Its first vertex lies in $Q^+$ and precedes $v$ by \eqref{eq:separation}, so $u$ also exists.
		The defining inequalities for $u$ and $v$
		give $u,v\in W_0$.
		By the choice of $u$, every internal vertex $w$
		of the $u$--$v$ subpath satisfies $a(w)\ge b_0+4$.
		Since $b(v)\ge a_0-3$, \eqref{eq:separation}
		gives $a(v)\ge b_0+4$ as well.
		By the choice of $v$, every vertex $w\ne v$
		on this subpath satisfies $b(w)\le a_0-4$.
		Applying Lemma~\ref{lem:levels}\textup{(ii)}
		to the first arc $uw$ and last arc $w'v$
		of the $u$--$v$ subpath gives
		$b(u)\ge a(w)\ge b_0+4$ and
		$a(v)\le b(w')\le a_0-4$.
		Since $u,v\in W_0$, we have
		$b(u)=a(u)+1$ and $b(v)=a(v)+1$.
		Together with $a(u)\le b_0+3$ and
		$b(v)\ge a_0-3$, these inequalities yield
		$a(u)=b_0+3$ and $b(v)=a_0-3$.
		Since $u,v\in W_0$, we further obtain
		\begin{equation}\label{eq:aux-endpoints}
			b(u)=b_0+4
			\quad\text{and}\quad
			a(v)=a_0-4.
		\end{equation}
		We call these $50N$ subpaths \textbf{auxiliary paths}.
		Every vertex $w$ on an auxiliary path satisfies
		\begin{equation}\label{eq:aux-levels}
			a(w)\ge b_0+3
			\quad\text{and}\quad
			b(w)\le a_0-3.
		\end{equation}
		Thus each auxiliary path avoids $Q^+\cup Q^-$.
		
		We next select a subfamily of these auxiliary paths. Since  $N=s+\ell$ and $|Q^+|\geq 80N$,  for every $x\in X$ we have
		$d_{Q^+}^+(x)+d_{Q^+}^-(x)
		\ge |Q^+|-(\ell-1)>50N.$
		Thus at most one sign $\nu\in\{+,-\}$ satisfies
		$d_{Q^+}^\nu(x)<25N$.
		For each $x\in X$, if such a sign $\nu$ exists,
		include $N_D^\nu(x)\cap Y$ among the sets
		$S_1,\ldots,S_h$, where $h$ may be zero.
		Since each $x$ contributes at most one set,
		we have $h\le |X|\le30N$.
		If $h=0$, retain all $50N$ auxiliary paths.
		Otherwise, apply Lemma~\ref{lem:half} to
		the vertex sets of the $50N$ auxiliary paths
		and the sets $S_1,\ldots,S_h$.
		In either case, we can select at least
		$(50N-h)/2\ge10N$ auxiliary paths whose union
		contains at most half of the vertices of each $S_j$,
		$j\in[h]$.

		\begin{figure}[htbp]
			\centering
			\begingroup%
			\definecolor{prInk}{HTML}{172433}%
			\definecolor{prRed}{HTML}{B12A32}%
			\definecolor{prBlue}{HTML}{365F7D}%
			\definecolor{prOuter}{HTML}{F7F9FC}%
			\definecolor{prInner}{HTML}{E9F0F6}%
			\definecolor{prEnds}{HTML}{D6E4EF}%
			\resizebox{.85\linewidth}{!}{%
				\begin{tikzpicture}[
					x=1cm,y=1cm,>=stealth,line cap=round,line join=round,
					every node/.style={inner sep=1pt,text=prInk,font=\small},
					outer set/.style={draw=prBlue,line width=.62pt,rounded corners=4pt,
						dash pattern=on 4pt off 2.6pt,fill=prOuter},
					inner set/.style={draw=prBlue,line width=.52pt,rounded corners=3pt,
						dash pattern=on 2pt off 1.7pt,fill=prInner},
					terminal set/.style={draw=prBlue!75,line width=.43pt,
						rounded corners=8pt,fill=prEnds},
					lobe/.style={draw=prBlue,line width=.5pt,fill=white},
					fan/.style={draw=prInk,line width=.51pt,->},
					original/.style={draw=prInk,line width=.77pt},
					revised/.style={draw=prRed,line width=1.18pt},
					set name/.style={text=prBlue,font=\normalsize},
					path name/.style={font=\normalsize}
					]
					% S and X are each shown in two portions. Y excludes the seven
					% vertices at each end of every long original path.
					\draw[outer set] (5.47,-2.48) rectangle (9.23,2.85);
					\node[set name] at (7.35,2.52) {$Y$};
					\foreach \origin/\orient/\letter in {0/1/A,14.70/-1/B}{
						\begin{scope}[shift={(\origin,0)},xscale=\orient]
							\draw[outer set] (0,-2.48) rectangle (4.12,2.85);
							\draw[inner set] (.16,-2.34) rectangle (2.96,2.71);
							\draw[terminal set] (2.11,-2.20) rectangle (2.80,2.57);
							\node[set name] at (1.03,2.39) {$S$};
							\node[set name] at (2.455,2.29) {$\letter$};
							\node[set name] at (3.54,2.39) {$X$};
							\foreach \yy in {.78,-.78}{
								\foreach \xx in {1.03,2.455,3.54}{
									\foreach \dy in {-.115,0,.115}{
										\fill[prBlue] (\xx,{\yy+\dy}) circle[radius=.58pt];
									}
								}
							}
						\end{scope}
					}
					% Three typical rows.  Each oval contains only A_j or B_j.
					\foreach \j/\heightrow in {1/1.55,i/0,p/-1.55}{
						\begin{scope}[shift={(0,\heightrow)}]
							\draw[lobe] (1.03,0) ellipse [x radius=.65cm,y radius=.565cm];
							\draw[lobe] (13.67,0) ellipse [x radius=.65cm,y radius=.565cm];
							\node at (.78,0) {$A_{\j}$};
							\node at (13.92,0) {$B_{\j}$};
							\node at (2.455,-.32) {$a_{\j}$};
							\node at (12.245,-.32) {$b_{\j}$};
							% A_j -> a_j and b_j -> B_j.  Place arrows away from the vertices.
							\foreach \xx/\dy in {1.25/.39,1.35/0,1.25/-.39}{
								\draw[prInk,line width=.51pt] (\xx,\dy) -- (2.455,0);
								\draw[prInk,line width=.51pt] (12.245,0) -- ({14.70-\xx},\dy);
								\draw[fan] (\xx,\dy) -- (1.95,{.505*\dy/(2.455-\xx)});
								\draw[fan] (12.245,0) -- (12.875,{.630*\dy/(2.455-\xx)});
								\fill[prInk] (\xx,\dy) circle[radius=1.22pt];
								\fill[prInk] ({14.70-\xx},\dy) circle[radius=1.22pt];
							}
							\draw[original] (2.455,0) -- (6.98,0) (7.72,0) -- (12.245,0);
							\foreach \xx in {7.19,7.35,7.51}
							\fill[prInk] (\xx,0) circle[radius=.71pt];
							\foreach \xx in {6.37,8.47}
							\draw[original,->] ({\xx-.30},0) -- (\xx,0);
						\end{scope}
					}
					% Replace the middle portion of P_i. Only u and v are required
					% to be in W_0. The auxiliary path lies in Y.
					\coordinate (xi) at (5.21,0);
					\coordinate (yi) at (9.49,0);
					\coordinate (auxu) at (6.01,.78);
					\coordinate (auxv) at (8.69,.78);
					\draw[revised] (2.455,0) -- (xi) -- (auxu) -- (6.98,.78)
					(7.72,.78) -- (auxv) -- (yi) -- (12.245,0);
					\foreach \xx in {7.19,7.35,7.51}
					\fill[prRed] (\xx,.78) circle[radius=.8pt];
					\draw[revised,->,shorten >=.44cm] (xi) -- (auxu);
					\foreach \xx in {6.61,8.26}
					\draw[revised,->] ({\xx-.32},.78) -- (\xx,.78);
					\draw[revised,->,shorten >=.44cm] (auxv) -- (yi);
					% The terminal vertex and the two neighbouring path vertices lie in X.
					\foreach \yy in {1.55,0,-1.55}{
						\foreach \xx in {2.455,3.30,3.81,10.89,11.40,12.245}
						\fill[prInk] (\xx,\yy) circle[radius=1.53pt];
					}
					% Vertices 4, 5, 6 from each end. The seventh vertices are x_i, y_i.
					\foreach \xx in {4.37,4.67,4.95,9.75,10.03,10.33}
					\fill[prInk] (\xx,0) circle[radius=1.53pt];
					\foreach \pt in {xi,yi,auxu,auxv}
					\fill[prRed] (\pt) circle[radius=1.95pt];
					\node[below=4pt] at (xi) {$x_i$};
					\node[below=4pt] at (yi) {$y_i$};
					\node[above left=1pt,text=prRed] at (auxu) {$u$};
					\node[above right=1pt,text=prRed] at (auxv) {$v$};
					\node[path name] at (7.35,1.91) {$P_1$};
					\node[path name] at (7.35,-.33) {$P_i$};
					\node[path name] at (7.35,-1.19) {$P_p$};
					\node[path name,text=prRed] at (7.35,1.12) {$R_i$};
					\node[text=prBlue] at (7.35,-2.06) {$\{u,v\}\subseteq W_0\subseteq Y$};
				\end{tikzpicture}%
			}
			\endgroup%
			\captionsetup{justification=centering,labelsep=colon}
			\caption{Construction of the paths $R_i$.}
			\label{fig:path-replacement}
		\end{figure}
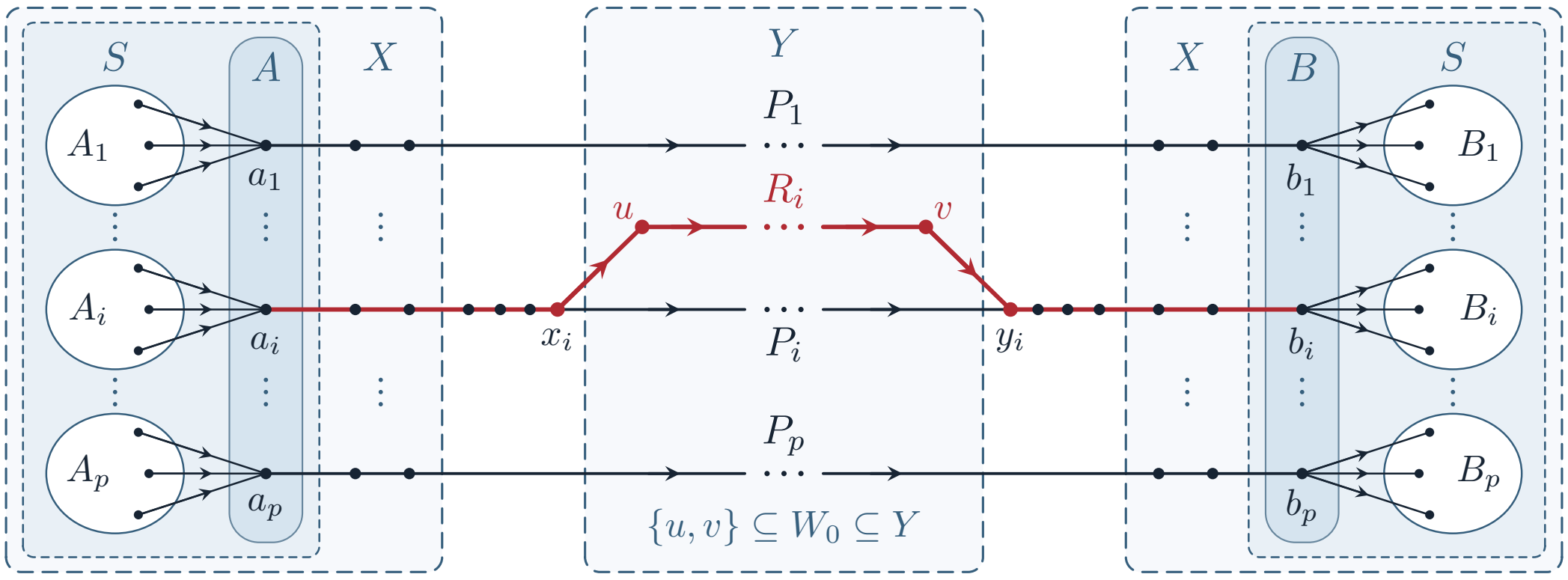
		
		We now use the selected auxiliary paths to replace
		the middle portions of the long paths $P_i$.
		For each $i\in[p]$ with $m_i\ge15$, let
		$x_i=v_{i,7}$ and $y_i=v_{i,m_i-6}$. 
		By \eqref{eq:path-levels} and
		\eqref{eq:aux-endpoints}, we have
		$a(x_i)\ge b_0+5>b(u)$ and
		$b(y_i)\le a_0-5<a(v)$.
		By Lemma~\ref{lem:levels}\textup{(ii)},
		neither $ux_i$ nor $y_iv$ is an arc of $D$.
		Since every vertex of $D$ has at most $\ell-1$
		non-neighbours and the auxiliary paths are
		pairwise disjoint, at most $2(\ell-1)$ selected
		paths lack an arc $x_iu$ or $vy_i$.
		As $10N\ge p+2\ell$, we can choose a distinct
		selected auxiliary path with both attachment arcs
		for each long $P_i$, and join its retained initial
		and final portions through this path to obtain $R_i$ (see Figure~\ref{fig:path-replacement}).

		The resulting paths $R_i$ are pairwise disjoint
		and meet $S$ only at their endpoints.
		By the construction of $Y$ and $R_i$, every vertex
		outside $Y$ belongs to $S$ or some $R_i$,
		while the vertices of $R_i$ inside $Y$ lie
		precisely on the auxiliary paths used in the
		replacements. Hence $F$ is obtained from $Y$
		by deleting these auxiliary paths, if any.
		Since these auxiliary paths avoid $Q^+\cup Q^-$
		and $X\cap Y=\emptyset$, we have
		$Q^+\cup Q^-\subseteq F$ and $X\cap F=\emptyset$.
		
		If $F=Y$, then \textup{(i)} follows from
		\eqref{eq:Y-degree}.
		Otherwise, fix $x\in X$ and $\nu\in\{+,-\}$. 
		If $d_{Q^+}^\nu(x)\ge25N$, then $Q^+\subseteq F$
		gives $d_F^\nu(x)\ge25N$.
		Otherwise, $N_D^\nu(x)\cap Y$ is one of the
		sets $S_1,\ldots,S_h$.
		By the selection of the auxiliary paths,
		those used in the replacements contain
		at most half of its vertices.
		Thus at least half of the vertices of
		$N_D^\nu(x)\cap Y$ remain in $F$.
		Hence, by \eqref{eq:Y-degree},
		$d_F^\nu(x)\ge\frac12d_Y^\nu(x)\ge25N.$ This proves \textup{(i)}.
		
		Let $v\in F$.
		If $a(v)\ge b_0+2$, then
		\eqref{eq:Qsize} and \eqref{eq:Q-directions} give
		$d_F^+(v)\ge |Q^+|-(\ell-1)
		\ge d^+-|S|-(\ell-1)\ge d^+-12p.$
		Otherwise, $a(v)\le b_0+1$.
		Since $F\subseteq Y$ and every vertex of
		$Y\setminus W_0$ satisfies $a(w)\ge b_0+6$,
		we have $v\in W_0$.
		By Lemma~\ref{lem:levels}\textup{(ii)},
		every out-neighbour $w$ of $v$ in $H$ satisfies
		$a(w)\le b(v)=a(v)+1\le b_0+2$.
		Thus, by \eqref{eq:aux-levels},
		no such neighbour lies on an auxiliary path,
		and at most four lie on each original path
		by \eqref{eq:path-levels}.
		Consequently,
		$d_F^+(v)\ge d_D^+(v)-|S|-4p
		\ge d^+-12p.$
		The in-degree bound follows by the dual argument.
		This proves \textup{(ii)}.
		
		Finally, every vertex $v\in V(D)\setminus(F\cup X)$
		lies on some original path $P_i$ but outside $X$,
		or on an auxiliary path used in a replacement.
		Thus, by \eqref{eq:path-levels} and
		\eqref{eq:aux-levels}, we have
		$a(v)\ge b_0+2$ and $b(v)\le a_0-2$.
		By \eqref{eq:Q-directions}, every neighbour
		of $v$ in $Q^+$ is an out-neighbour of $v$,
		and every neighbour of $v$ in $Q^-$
		is an in-neighbour of $v$.
		This proves \textup{(iii)} and completes
		the proof of the claim.\hfill$\square$
		
		\proofstep{Selecting disjoint vertex sets}{step:allocation}
		
		Let $R_1,\ldots,R_p$ and $F$ be as in
		Claim~\ref{claim:replacement}.
		For each $h\in[p]$, let
		\[
		U_h=A_h\mathbin{\dot\cup}V(R_h)\mathbin{\dot\cup}B_h.
		\]
		These sets partition $V(D)\setminus F$.
		Let
		\[
		W_h^+=\{v\in F:N_D^+(v)\cap A_h\ne\emptyset\}
		\quad\text{and}\quad
		W_h^-=\{v\in F:N_D^-(v)\cap B_h\ne\emptyset\}
		\]
		for every $h\in[p]$.
		By \eqref{eq:domination-counts} and
		Claim~\ref{claim:replacement}\textup{(ii)}, using
		$d^\nu\ge100N$ and $p\le5N/2$, we have
		\begin{equation}\label{eq:reserve-good}
			\begin{gathered}
				|F\setminus W_h^\nu|\le d^\nu/4+4(\ell-1),\\
				d_{W_h^\nu}^\nu(v)\ge3d^\nu/4-12p-4(\ell-1)
				\ge\max\{40N,\ell+|F\setminus W_h^\nu|\},
			\end{gathered}
		\end{equation}
		for every $h\in[p]$, $v\in F$ and $\nu\in\{+,-\}$.

		We now randomly partition $F$ into $2t-2$
		(possibly empty) vertex classes, assigning each
		vertex independently according to the
		probabilities specified below.
		For any class $T$, let $q_T$ denote the probability
		that a given vertex belongs to $T$.
		For each $i\in[t]\setminus\{1,2\}$, introduce two
		distinct classes $T_{i,1},T_{i,2}$, each with
		$q_T=k_i/(3N)$.
		Introduce two further classes $T_1,T_2$, each with
		$q_T=1/2-(s-k_1-k_2)/(3N)
		=1/6+(\ell+k_1+k_2)/(3N)$.
		These probabilities sum to one.
		For any class $T$, let
		\[
		(r,M_T)=
		\begin{cases} 
			(s,F), & \text{if }T\in\{T_1,T_2\},\\(k_i,T),& \text{if }T=T_{i,j},
			\ 3\le i\le t,\ j\in\{1,2\}.
		\end{cases}
		\]
		
		An index $h\in[p]$ is \textbf{suitable} for
		a vertex class $T$ if, for both $\nu\in\{+,-\}$,
		\begin{equation}\label{eq:suitable}
			d_T^\nu(u)\ge r
			\quad\text{for every }u\in U_h,
			\quad\text{and}\quad
			d_{T\cap W_h^\nu}^\nu(v)\ge r
			\quad\text{for every }v\in M_T.
		\end{equation}
		
		We shall show that the random partition can be
		chosen so that $t$ distinct vertex classes can
		be selected, each satisfying $|T|>r$ and having
		at least $s$ suitable indices.
		
		Fix a vertex class $T$, and let
		$z=3Nq_T$ and $\eta=e^{2(r-1)-7z}$.
		Then $z=r$ if $T\notin\{T_1,T_2\}$, while
		$z=3N/2-(s-k_1-k_2)=N/2+\ell+k_1+k_2\ge N/2+3$ otherwise.
		Let $Y_T$ denote the number of indices $h\in[p]$
		for which at least one of the following conditions
		fails for some $\nu\in\{+,-\}$:
		\begin{enumerate}
			\item[\textup{(i)}]
			$d_{T\cap W_h^\nu}^\nu(v)\ge r$
			for every $v\in M_T$;
			
			\item[\textup{(ii)}]
			$d_T^\nu(x)\ge r$
			for every $x\in X\cap U_h$;
			
			\item[\textup{(iii)}]
			$|T\cap Q^\nu|\ge8r$ if $T\notin\{T_1,T_2\}$,
			and $|T\cap Q^\nu|\ge N$ otherwise.
		\end{enumerate}
		Recall that $p=\lfloor5N/2\rfloor$.
		Since condition \textup{(iii)} depends only on $T$
		and not on $h$, its failure implies $Y_T=p$. We next estimate the failure probabilities of
		the three conditions in turn.
		
		For condition \textup{(i)}, fix $h\in[p]$ and
		$\nu\in\{+,-\}$.
		Since $\delta(D[F])\ge |F|-\ell$ and
		\eqref{eq:reserve-good} verifies the degree condition,
		we apply Lemma~\ref{lem:sampling} with
		$H=D[F]$, $W=W_h^\nu$ and $q=q_T$.
		If $M_T=T$, Lemma~\ref{lem:sampling}\textup{(ii)}
		gives
		\[
		\mathbb P\left(
		\exists v\in T:
		d_{T\cap W_h^\nu}^\nu(v)<r
		\right)\le\eta.
		\]
		If $M_T=F$, Lemma~\ref{lem:sampling}\textup{(i)}
		and $q_T\ge1/6$ give
		\[
		\mathbb P\left(
		\exists v\in F:
		d_{T\cap W_h^\nu}^\nu(v)<r
		\right)\le\eta/q_T\le6\eta.
		\]

		For condition  \textup{(ii)}, fix $x\in X$ and
		$\nu\in\{+,-\}$.
		By Claim~\ref{claim:replacement}\textup{(i)}, $\mathbb E d_T^\nu(x)
		=q_Td_F^\nu(x)
		\ge25Nq_T=25z/3.$
		Hence \eqref{eq:tail} gives
		\[\mathbb P(d_T^\nu(x)<r)
		\le e^{2(r-1)-50z/7}\le\eta.\]
		
		For condition  \textup{(iii)}, the required threshold
		is at most $\lfloor r+7z\rfloor$, since
		$8r=r+7z$ if $T\notin\{T_1,T_2\}$,
		and $N\le2z\le r+7z$ otherwise.
		By \eqref{eq:Qsize},
		$\mathbb E|T\cap Q^\nu|
		=q_T|Q^\nu|\ge80z/3$.
		Thus \eqref{eq:tail} gives
		\[
		\begin{aligned}
			\mathbb P(\text{\textup{(iii)} fails for }\nu)
			\le\mathbb P(|T\cap Q^\nu|
			<\lfloor r+7z\rfloor)\le e^{2(\lfloor r+7z\rfloor-1)-160z/7}\le e^{2(r-1)-62z/7}\le\eta.
		\end{aligned}
		\]
		Since the sets $U_h$ are pairwise disjoint,
		$\sum_{h=1}^p|X\cap U_h|\le|X|.$
		Consequently,
		\begin{equation}\label{eq:expected-bad}
			\begin{aligned}
				\mathbb E Y_T
				&\le \sum\nolimits_{h=1}^p\sum\nolimits_{\nu\in\{+,-\}}
				\mathbb P(\text{\textup{(i)} fails for }h,\nu)
				+\sum\nolimits_{h=1}^p\sum\nolimits_{\nu\in\{+,-\}}
				\mathbb P(\text{\textup{(ii)} fails for }h,\nu)\\
				&\quad+p\sum\nolimits_{\nu\in\{+,-\}}
				\mathbb P(\text{\textup{(iii)} fails for }\nu)
				\le12p\eta+2|X|\eta+2p\eta\le40p\eta.
			\end{aligned}
		\end{equation}
		
		For every positive integer $r$, let
		$J_r=\{i\in[t]\setminus\{1,2\}:k_i=r\}$.
		Fix a positive integer $r$ with $J_r\ne\emptyset$.
		For the corresponding $2|J_r|$ vertex classes,
		$z=3Nq_T=r$, and hence
		$\eta=e^{2(r-1)-7r}=e^{-5r-2}$.
		If fewer than $|J_r|$ of these classes satisfy
		$Y_T\le N/5$, then more than $|J_r|$ of the
		$2|J_r|$ classes satisfy $Y_T>N/5$.
		Thus the sum of $Y_T$ over all $2|J_r|$ classes
		exceeds $|J_r|N/5$.
		By Lemma~\ref{lem:markov} and
		\eqref{eq:expected-bad}, we obtain 
		\[\begin{aligned}
			&\mathbb P\left(
			\left|\{T_{i,j}:i\in J_r,j\in [2],
			Y_{T_{i,j}}\le N/5\}\right|<|J_r|
			\right)
			\le\mathbb P\left(
			\sum\nolimits_{i\in J_r}\sum\nolimits_{j=1}^2
			Y_{T_{i,j}}>|J_r|N/5
			\right)\\
			&\quad\le
			(2|J_r|\cdot40p e^{-5r-2})/(|J_r|N/5)
			\le1000e^{-5r-2}.
		\end{aligned}
		\]
		Since $r=s$ and $z\ge N/2+3$ for $T_1,T_2$,
		Lemma~\ref{lem:markov} and \eqref{eq:expected-bad}
		give
		$\mathbb P(Y_{T_1}+Y_{T_2}>0)
		=\mathbb P(Y_{T_1}+Y_{T_2}\ge1)
		\le\mathbb E(Y_{T_1}+Y_{T_2})
		\le80p e^{2(s-1)-7(N/2+3)}$.
		Since $p=\lfloor5N/2\rfloor\le5N/2$
		and $N=s+\ell$, we have
		\[
		\begin{aligned}
			&\mathbb P\left(
			\exists r\ge1:
			\left|\{T_{i,j}:i\in J_r,j\in [2],
			Y_{T_{i,j}}\le N/5\}\right|<|J_r|
			\right)
			+\mathbb P(Y_{T_1}+Y_{T_2}>0)\\
			&\le1000\sum\nolimits_{r\ge1}e^{-5r-2}
			+200N e^{-3N/2-23}
			=1000/(e^2(e^5-1))
			+200N e^{-3N/2-23}<1.
		\end{aligned}
		\]
		
		Fix a partition of $F$ for which none of the above
		failures occurs.
		For each $r$ with $J_r\ne\emptyset$, at least
		$|J_r|$ of the $2|J_r|$ classes $T_{i,j}$,
		$(i,j)\in J_r\times[2]$, satisfy
		$Y_{T_{i,j}}\le N/5$.
		Choose $|J_r|$ such classes and denote them by
		$T_i$, $i\in J_r$.
		
		For each $T\in\{T_1,T_2\}$, we have $Y_T=0$,
		so conditions \textup{(i)}--\textup{(iii)} hold
		for every $h\in[p]$ and $\nu\in\{+,-\}$.
		Since $M_T=F$ and $r=s$, condition \textup{(i)}
		gives $d_T^\nu(v)\ge d_{T\cap W_h^\nu}^\nu(v)\ge s$
		for every $v\in F$.
		Since $X\subseteq\bigcup_{h=1}^p U_h$,
		condition \textup{(ii)} gives
		$d_T^\nu(v)\ge s$ for every $v\in X$.
		
		By condition \textup{(iii)}, we have
		$|T\cap Q^\nu|\ge N$.
		Thus Claim~\ref{claim:replacement}\textup{(iii)}
		gives
		$d_T^\nu(v)\ge |T\cap Q^\nu|-(\ell-1)
		\ge N-(\ell-1)>s$
		for every $v\in V(D)\setminus(F\cup X)$.
		Consequently,
		\begin{equation}\label{eq:all-large-neighbours}
			d_{T_j}^\nu(v)\ge s
			\quad\text{for every }v\in V(D),
			\ j\in\{1,2\},\ \nu\in\{+,-\}.
		\end{equation}
		By \eqref{eq:all-large-neighbours}, condition
		\textup{(i)}, and \eqref{eq:suitable}, every
		$h\in[p]$ is suitable for both $T_1$ and $T_2$.
		Moreover, $|T_j|\ge|T_j\cap Q^+|\ge N>s$
		for $j\in\{1,2\}$.
		
		Now let $T=T_i$ for some $i\ge3$, and let
		$r=k_i$.
		Since failure of condition \textup{(iii)}
		would imply $Y_T=p$, the inequality
		$Y_T\le N/5<p$ gives
		$|T\cap Q^\nu|\ge8r$
		for both $\nu\in\{+,-\}$.

		For each $\nu\in\{+,-\}$, let
		$B^\nu=\{v\in V(D)\setminus(F\cup X):
		d_T^\nu(v)<r\}$.
		By Claim~\ref{claim:replacement}\textup{(iii)},
		every $v\in B^\nu$ has at least
		$|T\cap Q^\nu|-(r-1)>(7/8)|T\cap Q^\nu|$
		non-neighbours in $T\cap Q^\nu$.
		Counting non-adjacent pairs between $B^\nu$
		and $T\cap Q^\nu$ gives
		$(7/8)|B^\nu|\,|T\cap Q^\nu|
		\le(\ell-1)|T\cap Q^\nu|$,
		and hence $|B^\nu|\le8(\ell-1)/7$.
		For every $h$ not counted by $Y_T$,
		condition \textup{(i)} guarantees the second requirement
		in \eqref{eq:suitable}, while condition \textup{(ii)} guarantees
		the first requirement for vertices in $X\cap U_h$.
		Thus $h$ can be unsuitable only if
		$U_h\cap(B^+\cup B^-)\ne\emptyset$.
		Since the sets $U_h$ are pairwise disjoint,
		at most $|B^+|+|B^-|\le 16(\ell-1)/7$
		further indices can be unsuitable.
		Consequently, $T$ has at least
		$p-N/5-16(\ell-1)/7>s$ suitable indices,
		where the last inequality follows from
		$p=\lfloor 5N/2\rfloor$ and $N=s+\ell$.
		Moreover, $|T|\ge |T\cap Q^+|\ge 8r>r$.
		
		Thus $T_1,\ldots,T_t$ are pairwise disjoint,
		$|T_i|>k_i$ for every $i\in[t]$, and each
		$T_i$ has at least $s$ suitable indices.
		
		\proofstep{Constructing the partition}{step:partition}
		
		Since $\sum_{i=1}^t k_i=s$ and each $T_i$ has
		at least $s$ suitable indices, we can greedily
		choose pairwise disjoint sets $I_i\subseteq[p]$,
		$i\in[t]$, with $|I_i|=k_i$, consisting of indices
		suitable for $T_i$. Indeed, before choosing $I_i$,
		at most $s-k_i$ indices have been used, leaving
		at least $k_i$ suitable indices available.
		As $p\ge2s$, choose a further set
		$I_*\subseteq[p]\setminus\bigcup_{i=1}^t I_i$
		with $|I_*|=s$.
		
		Place $T_i\cup\bigcup_{h\in I_i}U_h$ in $V_i$
		for every $i\in[t]$.
		For each $h\in I_*$, place $A_h$ in $V_1$,
		assign the vertices of $R_h$ alternately to
		$V_2,V_1$ starting with $a_h\in V_2$, and place
		$B_h$ in the part among $V_1,V_2$ opposite to $b_h$.
		Place all remaining vertices in $V_1$.
		This gives a partition
		$V(D)=V_1\mathbin{\dot\cup}\cdots\mathbin{\dot\cup}V_t$.
		By \eqref{eq:suitable} and
		\eqref{eq:all-large-neighbours},
		\begin{equation}\label{eq:part-neighbours}
			d_{T_i}^\nu(v)\ge k_i
			\quad\text{for every }i\in[t],\
			v\in V_i,\ \nu\in\{+,-\}.
		\end{equation}

		\medskip
		\noindent\textbf{Connectivity within each part.}
		Fix $i\in[t]$ and $Z\subseteq V_i$ with $|Z|<k_i$.
		Since the sets $U_h$, $h\in I_i$, are disjoint,
		some $h\in I_i$ satisfies $U_h\cap Z=\emptyset$.

		By \eqref{eq:suitable}, every vertex
		$x\in T_i\setminus Z$ has an out-neighbour
		$w^+\in(T_i\cap W_h^+)\setminus Z$ and an
		in-neighbour $w^-\in(T_i\cap W_h^-)\setminus Z$.
		By the definitions of $W_h^+$ and $W_h^-$,
		there exist $a\in A_h$ and $b\in B_h$
		such that $w^+\to a$ and $b\to w^-$.
		Since $A_h\to a_h$ and $b_h\to B_h$,
		we obtain directed paths
		$x\to w^+\to a\to a_h$ and
		$b_h\to b\to w^-\to x$ in $D[V_i]-Z$.
		By \eqref{eq:part-neighbours}, every vertex
		$x\in V_i\setminus Z$ has an out-neighbour
		$u$ and an in-neighbour $v$ in $T_i\setminus Z$.
		Since $u$ reaches $a_h$ and $v$ is reachable
		from $b_h$, every vertex of $V_i\setminus Z$
		reaches $a_h$ and is reachable from $b_h$.
		Since $R_h$ is an $a_h$--$b_h$ path avoiding $Z$,
		every ordered pair of vertices in $V_i\setminus Z$
		is joined by a directed walk through $a_h$
		and $b_h$. Thus $D[V_i]-Z$ is strong.
		As $|V_i|\ge|T_i|>k_i$, this proves
		Theorem~\ref{thm:strong}\textup{(i)}.
		
		\medskip
		\noindent\textbf{Connectivity across the parts.}
		Let $X_1,X_2\subseteq V(D)$ be disjoint with
		$V_j\subseteq X_j$ for $j=1,2$, and let
		$Z\subseteq X_1\cup X_2$ with $|Z|<s$.
		Write $H'=D[X_1,X_2]-Z$.
		Since $|I_*|=s$ and the $U_h$ are disjoint,
		choose $h\in I_*$ with $U_h\cap Z=\emptyset$.
		Let $j\in\{1,2\}$ satisfy $B_h\subseteq V_j$.
		
		By \eqref{eq:suitable} and the assignment of $U_h$,
		every vertex of $T_1\setminus Z$ reaches $a_h$
		through $(T_2\cap W_h^+)\setminus Z$ and $A_h$,
		and every vertex of $T_j\setminus Z$ is reachable
		from $b_h$ through $B_h$ and
		$(T_{3-j}\cap W_h^-)\setminus Z$.
		All these paths lie in $H'$.
		By \eqref{eq:all-large-neighbours}, every vertex
		of $H'$ has an in-neighbour and an out-neighbour
		in $T_1\setminus Z$ or $T_2\setminus Z$,
		whichever lies on the opposite side of $(X_1,X_2)$.
		Consequently, every vertex of $H'$ reaches
		$T_1\setminus Z$ and is reachable from
		$T_j\setminus Z$ by paths of length at most two.
		Hence every vertex of $H'$ reaches $a_h$
		and is reachable from $b_h$.
		Since the alternating path $R_h$ lies in $H'$
		and joins $a_h$ to $b_h$, the digraph $H'$ is strong.
		As $|T_1|,|T_2|>s$, the digraph $D[X_1,X_2]$
		is $s$-strong, proving
		Theorem~\ref{thm:strong}\textup{(ii)}.
	\end{proof}

	\section*{Funding}
	The National Natural Science Foundation of China (Nos.\ 12461064, 12061056) and the Ningxia Natural Science Foundation (No.\ 2023AAC02001) supported this research.
	
	\section*{Declaration on the use of AI}
	The authors used ChatGPT (OpenAI) to discuss proof strategies, examine mathematical arguments, and improve the exposition. The authors take full responsibility for the content of this manuscript.


\begin{thebibliography}{99}
		\bibitem{AS} N.~Alon and J.~H.~Spencer, \emph{The Probabilistic Method}, fourth edition, Wiley, 2016.
		\bibitem{BJG} J.~Bang-Jensen and G.~Gutin, \emph{Digraphs: Theory, Algorithms and Applications}, second edition, Springer, London, 2009.
		\bibitem{Frank} A.~Frank, \emph{Connections in Combinatorial Optimization}, Oxford University Press, 2011.
		\bibitem{GL} A.~Gir\~ao and S.~Letzter, \emph{Partitioning a tournament into sub-tournaments of high connectivity}, Combinatorica \textbf{45} (2025), Article~34.
		\bibitem{Hajnal1983} P.~Hajnal, \emph{Partition of graphs with condition on the connectivity and minimum degree}, Combinatorica \textbf{3} (1983), 95--99.
		\bibitem{KangKim2020} D.~Y.~Kang and J.~Kim, \emph{On $1$-factors with prescribed lengths in tournaments}, Journal of Combinatorial Theory, Series B \textbf{141} (2020), 31--71.
		\bibitem{KKO} J.~Kim, D.~K\"uhn and D.~Osthus, \emph{Bipartitions of highly connected tournaments}, SIAM Journal on Discrete Mathematics \textbf{30} (2016), 895--911.
		\bibitem{KuhnOsthus2003} D.~K\"uhn and D.~Osthus, \emph{Partitions of graphs with high minimum degree or connectivity}, Journal of Combinatorial Theory, Series B \textbf{88} (2003), 29--43.
		\bibitem{KOT} D.~K\"uhn, D.~Osthus and T.~Townsend, \emph{Proof of a tournament partition conjecture and an application to $1$-factors with prescribed cycle lengths}, Combinatorica \textbf{36} (2016), 451--469.
		\bibitem{QYZ} Y.~Qi, J.~Yan and J.~Zhou, \emph{Bipartitions with prescribed order of highly connected digraphs}, arXiv:2402.16593v1 (2024). \url{https://arxiv.org/abs/2402.16593v1}.
		\bibitem{Thomassen1983} C.~Thomassen, \emph{Graph decomposition with constraints on the connectivity and minimum degree}, Journal of Graph Theory \textbf{7} (1983), 165--167.
		\bibitem{our2026} J.~Zhou, J.~Yan and Y.~Gao, \emph{A linear bound for a connectivity partition in graphs}, arXiv:2610.09365 (2026).
	\end{thebibliography}
\end{document}